\documentclass[12point,reqno]{article}
\usepackage{amssymb,amsmath,amsthm}
\usepackage{graphicx}  
 \usepackage[usenames,dvipsnames]{color}
 \usepackage{enumerate}
 \usepackage[left=3.5cm,top=3cm,right=3.5cm,bottom=3cm]{geometry}

\renewcommand{\le}{\leqslant}
\renewcommand{\ge}{\geqslant}
\newcommand{\cc}{\mathrm{c}}
\newcommand{\calG}{\mathcal{G}}

\newcommand{\cA}{\mathcal{A}}
\newcommand{\cSi}{\mathcal{P}_k}
\newcommand{\cG}{\mathcal{P}}
\newcommand{\cO}{\mathcal{Q}}
\newcommand{\OO}{Q}
\newcommand{\GG}{P}
\newcommand{\rt}{h} 
\newcommand{\BG}{F} 

\newcommand{\bs}{\mathbf{s}}

\renewcommand{\Pr}{\mathbb{P}}
\newcommand{\E}{\mathbb{E}}

\newtheorem{theorem}{Theorem}
\newtheorem{lemma}[theorem]{Lemma}
\newtheorem{corollary}[theorem]{Corollary}

\def\blackslug{\hbox{\kern1pt\vrule height6pt width4pt depth1pt\kern1pt}}
\def\qed{\penalty 500\hbox{\quad\blackslug}\ifmmode\else\par
                   \vskip4.5pt plus3pt minus2pt\fi}

\newcommand{\remove}[1]{}

\title{Linear time sampling of regular graphs via reciprocal rejection}

\author{Oliver Riordan\thanks{Mathematical Institute, University of Oxford, 24--29 St Giles', Oxford OX1 3LB, UK. 
E-mail: {\tt oliver.riordan@maths.ox.ac.uk}.}
\and Nick Wormald\thanks{School of Mathematics, Monash University VIC 3800, Australia.
Email: {\tt nick.wormald@monash.edu}.   Research supported by the ARC grant DP220103074.}
}
\date{}
\begin{document}
\maketitle

\begin{abstract}
We give an algorithm for generating   $d$-regular graphs on $n$ vertices uniformly at random, that runs in time that is essentially linear (in the size of  the output) when $d=O(\sqrt n)$. This improves the best previous result, of Arman, Gao and Wormald, which was $O(dn+d^4)$ for $d=o(\sqrt n)$.  In addition to being faster, our algorithm is considerably simpler than theirs.
\end{abstract}

\section{Introduction}

In this paper we have two aims; the first is to provide a relatively simple algorithm (with a relatively simple proof of correctness) for exact uniform sampling from the set $\calG_{n,d}$ of $d$-regular graphs on $[n] =\{1,2,\ldots,n\}$ with linear expected running time (in the size of the output), for any $d=d(n)=O(\sqrt{n})$. This improves the current best algorithm, given in~\cite{AGW}, which has expected running time linear for $d=O(n^{1/3})$ and   $O(d^4)$ for $d=o(\sqrt{n})$. Although other approaches may well extend to the non-regular case and to larger $d$, we emphasize that our algorithm is particularly simple and so can still be of interest even if superseded later in terms of its range of applicability.

The second aim is to introduce two new ideas used to obtain our algorithm, which we hope may be useful elsewhere. Perhaps the most interesting of these is the relatively simple idea of \emph{reciprocal rejection sampling} described in Section~\ref{sec:rrs}. The second new idea is a type of two-step {\em switching}, described in Section~\ref{sec:switching}. To explain this a little more, we first give some context. 

Previous algorithms for exact uniform sampling of $d$-regular graphs with $n$ vertices in expected polynomial time, as well as the one here, begin with a random multigraph (see Section~\ref{s:outline} for how to do this) with possible loops and multiple edges. In the earliest versions,  the result is rejected if  it is not a simple graph. Later versions make successive alterations to the multigraph, called switchings, to reduce the numbers of unwanted edge types eventually to 0. This switching method was introduced by McKay and Wormald in~\cite{MWgen}, to obtain a $O(nd^3)$ algorithm for $d=O(n^{1/3})$. It required a more elaborate kind of switching than had been previously used in enumeration by McKay~\cite{M}. Over 25 years later, Gao and Wormald~\cite{GW} introduced some extra switchings that gave an algorithm for $d=o(n^{1/2})$, again with $O(nd^3)$ expected running time. This algorithm is rather more complicated, since it requires precomputation of many constants. Later, Arman, Gao and Wormald~\cite{AGW} reduced the running time to $O(nd+d^4)$ by introducing a technique called incremental relaxation, but the extra complications remained. In the present paper, the two-step switching avoids these extra complications. The reciprocal rejection technique avoids the need for incremental relaxation, and also produces an improved running time as mentioned above.

The sampling result we prove is the following.
\begin{theorem}\label{th1}
Let $2\le d=d(n)=O(\sqrt{n})$. Then   there is an algorithm described in the rest of the paper that, given $n$, outputs an exactly uniform sample from the set of $d$-regular simple graphs on $[n]$, with expected running time $O(nd)$.
\end{theorem}

We note here that our measure of time for the algorithm counts basic steps such as testing whether two vertices of a graph are adjacent, choosing a random vertex or edge, or random edge incident with a given vertex, finding the end vertices of a given edge, finding the $i$'th edge incident with a given vertex, and the corresponding operations on pairings. All these can easily be implemented in $\log n$ time, and often constant time given appropriate data structures. (Some discussion of appropriate data structures may be found in~\cite{MWgen}.) This does not take account of the length of the integers involved. Our algorithm only requires integers with $O(\log n)$ digits, so the effect of  the number of digits is not  very significant.

In the next section, we motivate reciprocal rejection sampling by describing the outline of our proof. In Section~\ref{sec:rrs}, we describe reciprocal rejection sampling in an abstract context, proving a corresponding general result. In the following sections we return to proving Theorem~\ref{th1}. Our final algorithm is a combination of three separate but very simple algorithms presented in these sections.

\section{Proof outline}  \label{s:outline} 

 We will assume throughout that $d=d(n)=o(n)$.  For our main results we assume  $d=O(\sqrt n)$, so we make this stronger assumption in this section until we come to stating Lemma~\ref{l:transformers}. As usual we first construct a $d$-regular \emph{configuration multigraph} $G=G(P)$ on $[n]$ by taking $n$ disjoint sets $V_i$ of size $d$, and letting $P$ be a uniformly random pairing of their union. We call the elements of the $V_i$ \emph{points}. Note that different $P$ can correspond to the same multigraph; we work throughout with the pairings. Let $\cG_{k,l,t}$ be the set of $P$ such that the corresponding multigraph $G(P)$ contains exactly $k$ double edges, $l$ loops, $t$ triple edges, no double loops and no quadruple (or higher multiplicity) edges. Trivially, conditional on $P$ being an element of a given $\cG_{k,l,t}$, it is uniformly distributed on this set. Note that $\cG_{0,0,0}$ is in  $d!^n$  to one correspondance with the set of graphs we are trying to sample, so our aim is to construct a uniformly random element of $\cG_{0,0,0}$.

Simple calculations (see~\cite[Lemma 3.2]{MWenum}) show that the expected numbers of double loops and quadruple or higher edges are of order $O(d^2/n)$ and $O(d^4/n^2)$ respectively, and in particular $O(1)$ (and in fact $o(1)$ when $d=o(\sqrt n)$). It follows by  similar standard calculations that the joint factorial moments of these two random variables are asymptotic to those of Poisson random variables with   bounded expected values when $d=O(\sqrt n)$.  (See similar calculations for short cycles by Bollob{\'a}s~\cite{B} and Wormald~\cite{W} for example.) Hence, there is a positive probability that there are none of these. So we start by generating a uniformly random $P$, checking whether it has none of these configurations, and if it does, simply restarting. After an expected number $O(1)$ of restarts we obtain a uniformly random  $P$ without them. Similar calculations show that the expected numbers of loops, double edges and triple edges are at most $d$, $d^2$ and $d^3/n$ respectively (see~\cite[Lemma 14]{GW} for example). Hence by Markov's inequality, for  large enough $K$, $L$ and $T$, we may assume similarly that $P$ has at most $K =O(d^2)$ double edges,    $L=O(d)$ loops,  and $T= O(d^3/n)$ triple edges, at the cost of multiplying the expected  running time by $O(1)$.
That is, $P$ belongs to the (disjoint) union of the sets $\cG_{k,l,t}$ for $0\le k\le K$, $0\le l\le L$ and $0\le t\le T$. We call such $P$ {\em good}.

Again following a standard idea, our algorithm will `push' the uniform measure  on $\cG_{k,l,t}$ to $\cG_{0,0,0}$ in steps which decrease the parameters one by one.  There will be three ingredients. In each, given an input chosen uniformly at random from $\cG_{k,l,t}$, we give an algorithm that either outputs an element of some set $\cG_{k',l',t'}$ or returns `failure', such that conditional on success, the output is uniformly random in $\cG_{k',l',t'}$. As long as the overall chance of failure is bounded away from $1$, everything works out; if we get failure at some stage, we just restart from the beginning.

To make this more precise, given two sets $\cG$ and $\cG'$, a \emph{$\cG$ to $\cG'$ uniform transformer}  is a  randomized  algorithm that takes as input some $P\in \cG$, and (using fresh randomness) either outputs $P'\in \cG'$ or returns failure, such that when the input is uniformly random on $\cG$, the output, conditioned on success, is uniformly random on $\cG'$. Such a transformer has \emph{failure probability $\eta$} if its expected failure probability on a uniformly random input  $P$  is $\eta$. It is \emph{rapid} if it runs in $O(1)$  expected time. (Our algorithm does not require such a fast transformer, since in the end these transforming steps will be much faster than generation of the initial pairing. However, $O(1)$ is what we can get.)

We will prove the following lemma. Our actual failure probabilities will be smaller than those listed below, which are just the ones needed for the overall plan to work.  Here, and throughout the paper, $K=O(d^2)$, $L=O(d)$ and $T=O(d^3/n)$. 
\begin{lemma}\label{l:transformers}
 Let $d=d(n)=o(n)$, and
let $k,l$ and $t$ be non-negative integers with $k\le K$, $l\le L$ and $t\le T$. 

(i) If $l\ge 1$, there is a rapid  uniform transformer from  $\cG_{k,l,t}$ to $\cG_{k,l-1,t}$ with failure probability $O(1/d)$.

(ii) If $t\ge 1$ there is a rapid uniform transformer from $\cG_{k,0,t}$ to $\cG_{k,0,t-1}$ with failure probability $O(n/d^3)$.

(iii)  If $d=O(\sqrt{n})$ and $k\ge 1$ there is a rapid uniform transformer from $\cG_{k,0,0}$ to $\cG_{k-1,0,0}$ with failure probability $O(1/d^2)$.
\end{lemma}

So far this is still a standard approach; and such transforming algorithms are given in~\cite{MWgen},~\cite{GW} and~\cite{AGW}, though they are not rapid; the new ingredients here are the rapidity of the algorithms, and how they work. We prove Lemma~\ref{l:transformers}  over several sections. Part (i) of the lemma, dealing with loops, is established in Section~\ref{sec:loop}, and serves to illustrate reciprocal rejection sampling   in a relatively simple setting.  We deal with Part (ii) in Section~\ref{sec:triple}. Part (iii) is significantly harder, and first requires some preparatory work counting the expected number of certain subconfigurations in a random pairing, given in Section~\ref{sec:bound}. We then complete the proof in Section~\ref{sec:switching} using a two-stage switching that may be of interest in its own right.

We next give the argument to obtain    Theorem~\ref{th1}  from   Lemma~\ref{l:transformers}, which follows the analogous arguments given in~\cite{MWgen},~\cite{GW} and~\cite{AGW}.

\begin{proof}[Proof of Theorem~\ref{th1} assuming Lemma~\ref{l:transformers}]
We perform a number of rounds as follows, stopping as soon as we complete a round without failing. Any failure within a round immediately terminates that round.

In each round we sample a uniformly random pairing $P$. If $P$ is not good, the round fails. If $P$ is good, it is in some $\cG_{k,l,t}$ with $k\le K$, $l\le L$ and $t\le T$. Now we perform $l$ loop steps, applying the transformer of type (i) above, then   $t$ triple edge steps using (ii) above, and finally $k$ double-edge steps using (iii). However, as soon as any step fails we stop, abandoning the round.

The key observation is that, within any single round, conditional on reaching $\cG_{k,l,t}$, we have a uniformly random element of $\cG_{k,l,t}$. Thus the probability of failure in a given loop step, given that we start the step, is $O(1/d)$, so the probability that all loop steps succeed is $(1-O(1/d))^{O(d)}=e^{-O(1)}$. Similarly for the other two types of step. So a given round succeeds with probability bounded away from zero. The initial sampling of a random pairing $P$ can easily be done in time $O(dn)$, so  the total   running time of one round is $O(dn+K+L+T)=O(dn+d^2+d^3/n)=O(dn)$, considering  the number of steps of each type. Multiplying by the expected number of rounds gives linear expected time until success of a round.
\end{proof}

In one step above we have an input set $\cG$ of pairings, and an output set $\cG'$. We transfer the uniform distribution using switchings, which correspond to a `big'  bipartite (multi-)graph $\BG$ with parts $\cG$, $\cG'$. Concretely, for each (valid) switching $\bs$ from $P\in \cG$ to $P'\in \cG'$ 
we represent $\bs$ by an edge  in $\BG$  joining $P$ to $P'$. For clarity in later descriptions, we refer to this edge as $(P,\bs,P')$. An idea from the above-mentioned papers is the following: starting at a random $P\in \cG$, follow a uniformly chosen random   edge $(P,\bs,P')$ incident with $P$. Then accept  $P'$ with probability
\[
 \frac{d(P)}{\Delta} \frac{\delta}{d(P')}
\]
where the function $d$ denotes the degree in  $\BG$, $\Delta$ is an upper bound for $\{ d(P):P\in \cG \}$, and $\delta$ is a lower bound for $\{d(P'):P'\in \cG'\}$. If the result is not accepted, we return failure. The idea behind this is very simple: for a given edge $(P,\bs,P')$ in $\BG$, $P$ is chosen with probability $1/|\cG|$ and hence this edge  is followed and accepted with probability exactly 
\[
 \frac{1}{|\cG|} \frac{1}{d(\GG)}  \frac{d(\GG)}{\Delta} \frac{\delta}{d(\GG')} = \frac{\delta}{|\cG|\Delta} \frac{1}{d(\GG')}.
\]
Summing over the $d(\GG')$ edges arriving at a given $\GG'\in \cG'$, we see that each $\GG'\in \cG'$ is output with exactly the same probability.

In practice, for each $\GG$ we will have some set (depending on $\GG$) of precisely $\Delta$  `potential' switchings which are easily selected from uniformly at random, but some of which turn out to be invalid due to certain constraints in the definition of the switching. So it is very easy to arrange  the first half of the accept/reject step: we can at first accept with probability $d(\GG)/\Delta$ by just picking one of the potential switchings uniformly at random, and accepting if it is valid. This gives the right probability for this half-step \emph{without calculating $d(\GG)$}. Of course this is not really surprising with hindsight.

 The main idea of reciprocal rejection sampling is that we can do something similar for the second half of the accept/reject step,  accepting with probability $\delta/d(\GG')$, which given the non-linear dependence (due to the non-fixed term, $d(\GG')$, being in the denominator rather than numerator) seems much more surprising.  This replaces the approach of the above-mentioned papers: in~\cite{MWgen} and~\cite{GW},  $d(\GG')$ is calculated by inclusion--exclusion, which (depending on the parameters) takes some time, whilst in~\cite{AGW} the ratio $\delta/d(\GG')$ is achieved in several steps (`incremental relaxation') which can individually  be treated more quickly ($O(d^2)$), but not as fast as in the present paper. This makes a difference when $d\gg n^{1/3}$ because the initial pairing takes time $O(dn)$ to generate, and this whole process is required $O(d^2)$ times throughout the algorithm.

A special feature of the setting we are considering that lends itself to the approach of reciprocal rejection sampling is that there is a concept of potential switchings that can create $P'$,  and the number of these is the same for each $P'$, and also the ones that are not `good' can be divided into a small number of classes, each having the same known cardinality. So the only problem is to figure out to what extent  these classes overlap. By manipulating the contribution from the overlaps into a form that appears in the numerator rather than the denominator, we can deal with these overlaps using the same principle that was used for $d(\GG)/\Delta$.

\section{Reciprocal rejection sampling in general}\label{sec:rrs}

Our setting is as follows. We have some set $\cO=\cO_n$ of objects ($\cG'$ in the example above), and a positive integer $d(\OO)$ for each $\OO\in \cO$ (the degree of $\OO$ in the big bipartite graph $\BG$ described above). We want to design a fast algorithm taking $\OO$ as input that returns `accept' with probability exactly $\delta/d(\OO)$, and `reject' otherwise, for some lower bound $\delta$ on $\{d(\OO):\OO\in \cO\}$.

We need the following assumptions for our approach to work; in the application to pairings, $S_0$ will be a set of potential switchings from a given $\OO= P'$ to any $P\in \cG$, and $S\subset S_0$ the subset of these potential switchings that are valid.

For a function $\rt=\rt(n)$, we say that a procedure is {\em $\rt$-rapid} if  its expected  running time is $O(\rt )$ when applied to any  $\OO\in \cO_n$ as $n\to\infty$.\footnote{For the method described in section \ref{s:outline} to work, it suffices if the expectation over a uniformly random $\OO\in \cO_n$ is sufficiently small. In fact the transformers we construct will have $O(1)$ expected (over randomness used by the algorithm) running time on the worst case input.} 

\medskip
\noindent
{\bf Assumptions:}
\begin{enumerate}[(i)]
\item
For each $\OO\in \cO$ there are sets $S_0(\OO)$ and `bad' sets $B_i(\OO)\subset S_0(\OO)$, $1\le i\le j$, where $j$ is fixed, such that
\[
 S(\OO) := S_0(\OO) \setminus \bigcup B_i(\OO)
\]
has size $d(\OO)$.
\item
\noindent
We have $|S_0(\OO)|=s_0$ and $|B_i(\OO)|=b_i$ for all $\OO\in \cO$, for some positive integers $s_0=s_0(n)$ and $b_i=b_i(n)$ that are known (i.e.\ part of the input for the algorithm).
\item
\noindent
There is a function   $\rt(n)$ such that given $\OO\in \cO_n$, for each $i$ we may \emph{$\rt$-rapidly sample} from $B_i(\OO)$, i.e., we can construct a uniformly random element of $B_i(\OO)$ in time $O(\rt)$.
\item
\noindent
Given $\bs\in B_i$ for some $i$, we can $\rt$-rapidly  check whether $\bs\in B_{i'}$ for a given $i'$.
\item
\noindent
 For some fixed $\epsilon>0$ we have $\sum_i b_i\le s_0(1/2-\epsilon)$. 
\end{enumerate}

\begin{theorem}\label{th_rrs}
Under the assumptions above, there is an $\rt$-rapid algorithm  that, given any particular $\OO\in \cO$ as input, returns `accept' with probability exactly $(s_0-\sum b_i)/d(\OO)$. Furthermore, the rejection probability is at most 
\begin{equation}\label{rrprob0}
 \sum_i  b_i  / s_0\le 1/2-\epsilon
\end{equation}
and also at most 
\begin{equation}\label{rrprob}
   \sum_{1\le i<i'\le j} \frac{|B_i(\OO)\cap B_{i'}(\OO)|}{s_0-\sum_i b_i} \le
  2 \sum_{1\le i<i'\le j} \frac{|B_i(\OO)\cap B_{i'}(\OO)|}{s_0}.
\end{equation}
 
\end{theorem}

\begin{proof}
Let $x:\cO\to [0,1]$ be any function. By an \emph{$x$-oracle} we mean an algorithm that, given $\OO$ as input, returns YES with probability $x(\OO)$ and NO otherwise. 

Note that an $\rt$-rapid $x$-oracle typically does not have time to look at the whole input $\OO$, and in particular may well not be able to calculate $x(\OO)$. 

Let $\delta=s_0-\sum b_i$. Then (suppressing the dependence of $S$ and the $B_i$ on $\OO$) for any $\OO\in \cO$ we have from assumptions (i) and (ii)  that 
\[
 |S|=|S_0\setminus \bigcup B_i| \ge |S_0|-\sum |B_i| = \delta,
\]
and our desired acceptance probability is
\[
 \pi(\OO) = \frac{\delta}{d(\OO)} = \frac{s_0-\sum b_i}{|S|}.
\]
Our aim is to construct an $\rt$-rapid $\pi$-oracle.
Now 
\[
 \pi(\OO)  =  \frac{s_0-\sum b_i}{s_0-|S_0\setminus S|} = \frac{s_0-\sum b_i}{s_0-\sum b_i + \sum b_i - |S_0\setminus S|}
 = \frac{1}{1+y},
\]
where, recalling that $S_0\setminus S= \bigcup B_i$,
\begin{equation}\label{yprod}
 y = \frac{\sum b_i - |\bigcup B_i|}{s_0-\sum b_i}
 = \frac{\sum b_i}{s_0-\sum b_i}  \frac{\sum b_i - |\bigcup B_i|}{\sum b_i}
 = \rho  z,
\end{equation}
say, 
where
\begin{equation}\label{rhodef}
 z =  \frac{\sum b_i - |\bigcup B_i|}{\sum b_i} \in [0,1] \text{\quad and\quad}
 \rho = \frac{\sum b_i}{s_0-\sum b_i}   < 1-2\epsilon,
\end{equation}
by assumption (v).

Suppose that we have somehow constructed an $\rt$-rapid $y$-oracle. The key observation is that it is then easy to use this to build the required $\rt$-rapid $\pi$-oracle. Indeed, we simply call the $y$-oracle repeatedly until the first time it returns NO, which since $y=\rho z<1-2\epsilon$ takes on average $O(1)$ calls and so $O(\rt)$ time. Then our $\pi$-oracle returns YES if and only if this first NO comes after an even number of YESs. The probability of this event is 
exactly
\[
 \sum_{k=0}^\infty y^{2k}(1-y) = \frac{1-y}{1-y^2} = \frac{1}{1+y} =  \pi(\OO),
\]
as required.

It remains to construct an $\rt$-rapid $y$-oracle. Now the factor $\rho=\tfrac{\sum b_i}{s_0-\sum b_i}$ in \eqref{yprod} is known (and does not depend on $\OO$).
  Since $y=\rho z$, in turn it suffices to construct an $\rt$-rapid $z$-oracle; then with probability $1-\rho$ we simply return NO, and with probability $\rho$ we call the $z$-oracle and return its answer.
(Note that, although we shall not use this fact here,   $\rho$ is often small --- it will be order $d/n$ in our application --- so in fact we can afford a somewhat slower $z$-oracle, since the expected number of calls to the $z$-oracle is $O(\rho)=O(d/n)$. This simple observation can be used to perform a very slight tweak to the argument in~\cite{AGW} to obtain running time $O(dn)$ for $d=o(\sqrt n)$, though still with a considerably more complicated algorithm than the one we give here.)
 
We still have to construct an $\rt$-rapid $z$-oracle. Let $B_i' = B_i \cap B_1^\cc \cap \cdots \cap B_{i-1}^\cc$, so $\bigcup B_i=\bigcup B_i'$, and the latter union is disjoint. Then
\[
 z = \frac{\sum b_i -|\bigcup B_i'|}{\sum b_i} = \frac{\sum (b_i -|B_i'|)}{\sum b_i} = \sum_i \frac{b_i}{\sum_k b_k} \frac{b_i-|B_i'|}{b_i}.
\]
Note that $B_i'\subset B_i$, so all these terms are positive. At this point we make a single $j$-way decision returning each value $i$ with probability $b_i/\sum_k b_k$ (which does not depend on $\OO$). If we get $i$ then we return YES with probability $(b_i-|B_i'|)/b_i$, and NO otherwise.

How do we do the last step? Simply $\rt$-rapidly sample an element $\bs$ uniformly from $B_i=B_i(\OO)$, which is possible by assumption (iii), and check whether it is in $B_i'$, which in turn is just a sequence of a fixed number of checks, whether or not $\bs\in B_{i'}$ for each $i' < i$. Each check can be done  $\rt$-rapidly by assumption (iv).

Finally, recall that the acceptance probability is $\pi(\OO) = \frac{s_0-\sum b_i}{d(\OO)}$. Hence the rejection probability is at most $\sum_i  b_i  / s_0$ since $d(\OO)\le s_0$. Also, since by inclusion-exclusion  
$$
d(\OO)\le  s_0-\sum_i b_i+\Sigma\qquad \mbox{where} \qquad \Sigma =  \sum_{i<i'}|B_i\cap B_{i'}|,
$$
the rejection probability is
$$
1-(s_0-\sum_i b_i)/d(Q)  \le   \frac{\Sigma}{s_0-\sum_i b_i+\Sigma} \le   \frac{\Sigma}{s_0-\sum_i b_i} ,
$$
as given in~\eqref{rrprob}.
\end{proof}

Of course, in applying the general result above there are a number of potential issues: is the overall rejection probability small enough? (We need to use~\eqref{rrprob} in our application, rather than just \eqref{rrprob0}.) Are there actually appropriate \emph{sampleable} sets $B_i$? And (unfortunately) our method seems to be relatively rigid in that it relies on the sets $B_i$ having the same size for all $\OO\in \cO$, as given by assumption (ii), which appears to prevent applying it to non-regular graphs.


\section{Loop phase}\label{sec:loop}

 At this point we return to the context described in Section~\ref{s:outline}, working in the standard configuration model for $d$-regular graphs. In particular, recall that $d=d(n)$ and
\begin{equation}\label{KLT}
 K=O(d^2),\quad L=O(d)\quad and\quad T=O(d^3/n).
\end{equation} 
In this section we describe how to carry out the loop phase of the algorithm, including use of reciprocal rejection sampling. We assume here that $d=o(n)$, though we only need the result later for $d=O(\sqrt n)$. Given a point $a\in \bigcup V_i$, we write $v(a)$ for the corresponding vertex, so $v(a)=i$ if and only if $a\in V_i$.

Our switchings will go from $\cG=\cG_{k,l,t}$ to $\cG'=\cG_{k,l-1,t}$. The next lemma proves part (i) of Lemma~\ref{l:transformers}. For convenience, we abbreviate 1-rapid to simply {\em rapid}. So a rapid procedure runs in $O(1)$ expected time.
\begin{lemma}\label{lem:loop}
Assume $d=o(n)$, and $k\le K$, $l\le L$, $t\le T$ with $l\ge 1$. There is a rapid uniform transformer  from $\cG=\cG_{k,l,t}$ to $\cG'=\cG_{k,l-1,t}$ with failure probability $O(d/n)$.
\end{lemma}
\begin{proof}
A \emph{loop switching} from $P\in \cG$ to $P'\in \cG'$, 
illustrated in Figure~\ref{f:loop}, will consist of replacing three pairs $ac'$, $ba'$, $cb'$ by the pairs $aa'$, $bb'$ and $cc'$, where $ac'$ is a loop in $P$ and $ba'$, $cb'$ are single edges vertex disjoint from each other and from $ac'$, such that the three edges added are single edges in $P'$, i.e., their (necessarily distinct) endvertices are not adjacent in $P$.
\begin{figure}
\hbox{\centerline{\includegraphics[width=10cm]{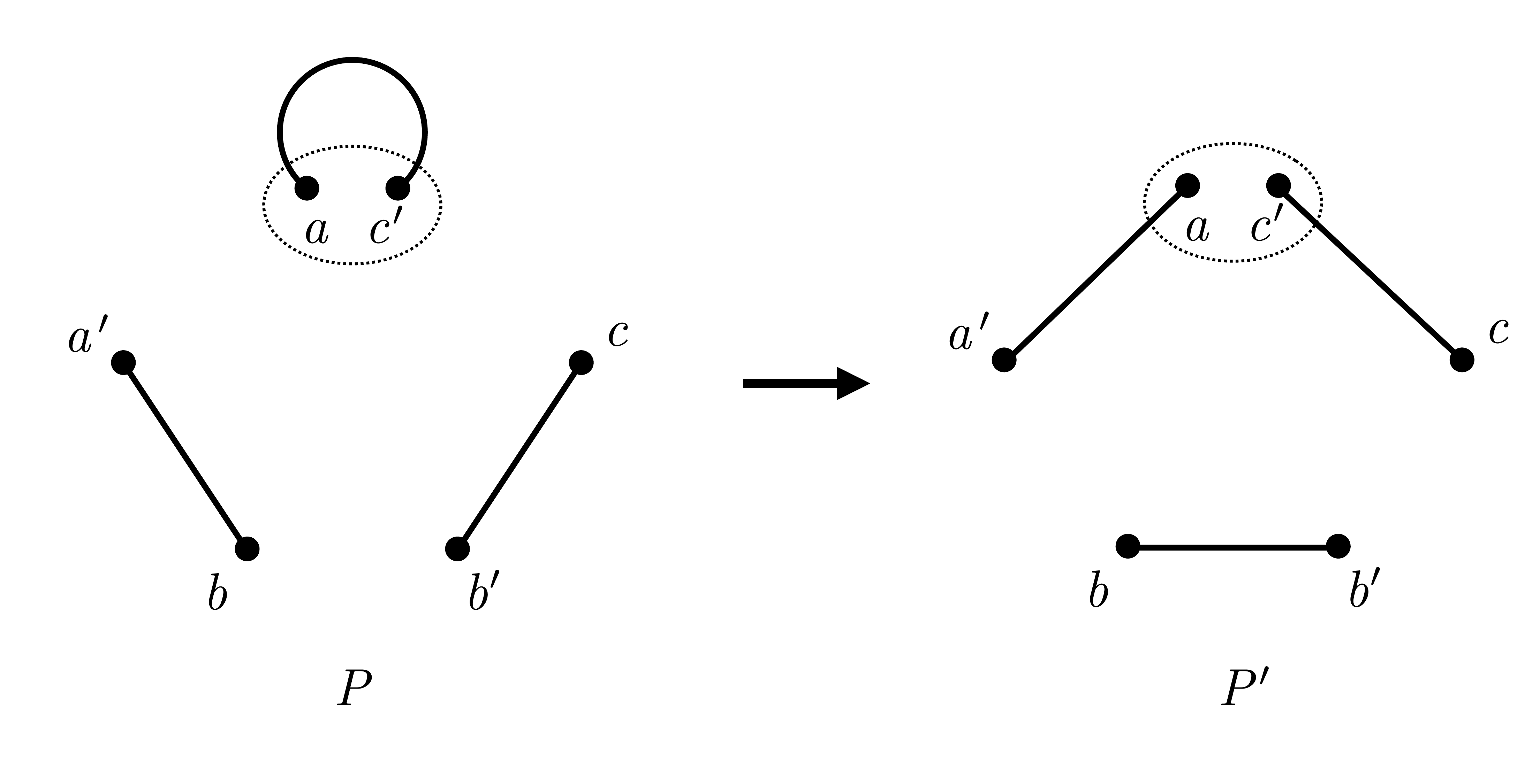}}}
\caption{The loop switching}\label{f:loop}
\end{figure} 

For counting purposes, we describe the switching by the $6$-tuple $\bs=(a,a',b,b',c,c')$. Thus $(P,\bs,P')$ is an edge in  the `big' bipartite graph $\BG$ in Section~\ref{s:outline}  if and only if $\bs$ describes a valid switching from $P$ to $P'$, which is if and only if we have
\[
 P' = P\setminus \big\{ \{a,c'\},\{b,a'\},\{c,b'\} \big\} \cup \big\{\{a,a'\},\{b,b'\},\{c,c'\} \big\},
\]
and the conditions required for the loop switching as described above are satisfied.

We start with the `forward rejection step'. Assume that $P\in \cG$ is chosen uniformly at random.  Pick a loop of $P$ uniformly at random, and randomly label the two elements of the corresponding pair as $a$ and $c'$.  A {\em simple} edge is one that is not a loop or part of a multiple edge.  Pick, independently with repetition permitted,  two  uniformly random  simple  edges $e$ and $f$, and label their ends randomly as $a'$, $b$ for $e$ and $c$, $b'$ for $f$. Note that given $P$, there are exactly $N=2^3 l (m-l-2k-3t)^2$ choices for $(a,a',b,b',c,c')$, where $m=dn/2$ is the total number of edges. We `forward reject' if the switching is not valid, which happens if any of the five vertices collide, or there is already an edge present parallel to $aa'$, $bb'$ or $cc'$. As described  in Section~\ref{s:outline}  this results in each valid switching being performed, given $P$ is at hand, with probability $1/N$. 

Choosing $ac'$ first, when we choose $e=ba'$, there are at most $2d$ choices incident with a given vertex, in particular with $v(a)=v(c')$, so the probability that $v(a')=v(a)$ or $v(b)=v(a)$ is at most $2d/(m-l-2k-3t)\sim 2d/m=O(1/n)$. Similarly, when choosing $f=cb'$, the probability of hitting one of the three already chosen vertices is $O(1/n)$.

Because $v(a)$ has at most $d$ neighbours, the probability there is already an edge between $v(a)$ and $v(a')$ is at most $O(d/n)$ (considering the choice of $ba'$ as above), and similarly for the other two forbidden edges (considering the choice of $cb'$). Finally, note that the condition that the edges switched are not parts of multiple edges or loops is automatically satisfied by the definition of the `potential switching' $(a,a',b,b',c,c')$. So the forward rejection probability is $O(d/n)$. 

Suppose the forward switching is indeed valid, and we carry it out to obtain $P'$. It remains to do the backward rejection, i.e., to accept the result with probability  $\delta /d (P')$, where  $d (P')$ is the number of  valid  switchings that can produce $P'$ and $\delta $ is a suitable constant.
 Here we use Theorem~\ref{th_rrs}. In principle, this rejection step could take the triple $(P,\bs,P')$ as input, but in fact (and presumably in any approach using Theorem~\ref{th_rrs}) the backward rejection step will take $P'$ as the only input, ignoring how we reached $P'$.

In the setting of Theorem~\ref{th_rrs} we take $\cO=\cG'=\cG_{k,l-1,t}$, and the input $\OO$ will be $P'$. We define $S_0$, the set of \emph{potential reverse switchings}, to consist of all $(a,a',b,b',c,c')$ such that $aa'$, $bb'$ and $cc'$ are pairs in $P'$ with $v(a)=v(c')$ and $a\ne c'$. Note that there are exactly $s_0=d^2(d-1)n^2$ such choices: for example we may choose $a$ arbitrarily from all $dn$ points, which then determines $a'$ (its partner). Then we have $d-1$ choices for $c'$, which determines $c$, and again $dn$ choices for $b$, which determines $b'$.

We next define the `bad' events (sets) $B_i$ so that $S_0\setminus \bigcup B_i$ is the set of all $\bs$ which are indeed valid reverse switchings from $P'$. It will be convenient to group these sets by labelling them as $B_{i,j}$ for certain pairs $(i,j)$.

Firstly, let $B_{1,1}$ consist of all $(a,a',b,b',c,c')\in S_0$ such that the pair $aa'$ is a loop or part of a multiple edge in $P'$. We think of this as an event, picking a random element from $S_0$, even though our algorithm actually never makes such a random choice. Define $B_{1,2}$ and $B_{1,3}$ similarly for $bb'$ and $cc'$.

Next, define six events $B_{2,j}$ of the form $v(x)=v(y)$ where $x\in \{a',a,c\}$ and $y\in \{b,b'\}$. In other words, these are the events that there is a vertex clash between (not within) the two components (top and bottom) in the right hand side of Figure~\ref{f:loop}. We do not need to consider $v(a')=v(c)$ as a bad event as this is already ruled out by $aa'$ not being in a multiple edge.

Next define the event $B_{3,1}$ that $P'$ contains a loop at $v(a)=v(c')$.

Finally, define the event $B_{4,1}$ that $P'$ contains a non-loop edge (single or double) joining $v(a')$ and $v(b)$, and a similar event $B_{4,2}$ for $cb'$.

It is easy to check that $(a,a',b,b',c,c')\in S_0$ describes a valid reverse switching from  $P'$ to some $P\in \cG$ if and only if none of the events $B_{i,j}$ holds. Indeed the complements $B_{1,j}^\cc$ ensure that the three edges we will remove when running the switching in reverse are all simple non-loop edges (and hence in particular that $v(a')\ne v(c)$, and so the vertices are distinct within each component). Then the  $B_{2,j}^\cc$ give us 5 distinct vertices, $B_{3,1}^\cc$ ensures that there is no double loop after the reverse switching, and the $B_{4,j}^\cc$ ensure that we create no multiple edges. Thus we do have
\[
 d(P') = |S_0\setminus \bigcup_{i,j}B_{i,j}|,
\]
which is assumption  (i) of Theorem~\ref{th_rrs}.

The (fixed) value of $s_0$ was noted above. To verify the remaining parts of assumptions  (ii) and (iii) it is convenient to argue probabilistically, picking a uniformly random element of $S_0$. We write $\Pr_\bs$ for this probability measure, so $\Pr_\bs(B_{i,j})=|B_{i,j}|/|S_0|$.

In picking a random element of $S_0$, clearly $(b,b')$ is independent of $(a,c',a',c)$. Moreover, we may pick the latter either by starting with a randomly ordered random pair $(a,a') \in P'$, and then picking one of the $(d-1)$ compatible choices for $c'$, or by starting with a random $(c,c')$, and picking one of the $d-1$ compatible choices for $a$. Thus each of the three pairs $(a,a')$, $(c,c')$ and $(b,b')$ is uniformly (though not independently) distributed over the $dn$ ordered pairs in $P'$. Now exactly $2l + 4k + 6t=O(d^2)$ such ordered pairs are loops or part of multiple edges.  Thus, recalling that $K$, $L$ and $T$ are all $O(d^2)$, we find that $\Pr_\bs(B_{1,j})=(2l+4k+6t)/(dn)=O(d/n)$ for $j=1,2,3$. Crucially, this probability, and hence the size of $B_{1,j}$, does not depend on $P'$. In the notation of Theorem~\ref{th_rrs}, we have 
\[
 |B_{1,j}(P')|=b_{1,j}=\frac{2l+4k+6t}{dn} \cdot s_0.
\]
Furthermore, we can uniformly sample from each such set. For example, for $B_{1,1}$, we first uniformly sample from the $2l+4k+6t$ pairs in loops or multiple edges (we assume our data structure lets us do this; we just need to be able to pick a random double edge etc.) and randomly order the ends to get $a$ and $a'$. Then continue as before, picking uniformly from the $d-1$ other $c'$ in the same vertex as $a$, and then a uniformly random ordered pair $(b,b')$.

Turning to the $B_{2,j}$, in picking uniformly from $S_0$ each of the vertices $v(b)$ and $v(b')$ is exactly uniformly distributed on $[n]$, because all vertices contain the same number, $d$, of points. Moreover, while not independent of each other, they are independent of $(a,c',a',c)$. It immediately follows that $\Pr_\bs(B_{2,j})=1/n$ and is again independent of $P'$. For sampling, consider for example the event $B_{2,1}$ that $v(a')=v(b)$. To sample from the $|S_0|/n=d^2(d-1)n$ such elements of $S_0$ we first pick a random vertex $v$, then let $a'$ and $b$ be independent random points at $v$ (i.e., elements of $V_v$), noting that they might be equal. Then $b'$ is the partner of $b$ and $a$ that of $a'$, and finally we pick $c'$ from the $(d-1)$ points at $v(a)$ distinct from $a$. Clearly each of the $ndd(d-1)=d^2(d-1)n$ choices arises with equal probability.

Next consider $B_{3,1}$. Since $P'\in \cG_{k,l-1,t}$, there are exactly $l-1$
vertices at which there is a loop, and since the vertex $v(a)=v(c')$ of a random element of $S_0$ is uniformly random, $\Pr_\bs(B_{3,1})=(l-1)/n$, which does not depend on $P'$ and is $O(d/n)$. Sampling is again easy: pick a random loop. Then let $a$ be a random point at its vertex, and $c'$ a random point at the same vertex distinct from $a$. Pick  $(b,b')$  randomly as usual.

Finally, recall that $B_{4,1}$ is the event that $v(a')$ and $v(b)$ are distinct vertices that are adjacent in $P'$. Picking from $S_0$, these two vertices are independent and uniformly random. There are exactly $2(m-l+1-k-2t)$ ordered pairs of distinct adjacent vertices in $P'$, so
\[
 \Pr_\bs(B_{4,j}) = \frac{2(m-l+1-k-2t)}{n^2} = O(d/n).
\]
Moreover, we can sample from such pairs of adjacent vertices (since we know exactly how many come from single, double and triple edges, and we can sample from each category), and then can continue by choosing $a'$ and $b$ as random points at the chosen vertices, and continuing to pick the rest of  $a,b',c,c'$  much as before. Moreover, the sampling can be done rapidly. This verifies assumptions (ii) and (iii) of Theorem~\ref{th_rrs}. Assumption (iv) is trivial to verify in this case.

It remains to check assumption (v) and bound the rejection probability. Since there are $O(1)$ sets $B_{i,j}$ to consider, and each has size $O((d/n)s_0)$ from the bounds on the $\Pr_\bs(B_{i,j})$ above, we have $\sum b_{i,j}/s_0=O(d/n)$. This is at most $1/3$ for $n$ large enough, since $d=o(n)$, which  gives (v). 
 By Theorem~\ref{th_rrs}, using only the crude bound \eqref{rrprob0}, the rejection probability in the reciprocal rejection sampling is $O(d/n)$. Since the probability of forward rejection was already shown to be $O(d/n)$, this completes the proof of Lemma~\ref{lem:loop}.
\end{proof}


\section{Triple edges}\label{sec:triple}

In this section we prove the following lemma, which establishes statement (ii) of Lemma~\ref{l:transformers}.

\begin{lemma}\label{lem:triple}
 Assume $d=o(n)$, $0\le k\le K$ and $1\le t\le T$.  There is a rapid uniform transformer  from  $\cG=\cG_{k,0,t}$ to $\cG'=\cG_{k,0,t-1}$ with failure probability $O(d/n)$.
\end{lemma}

\begin{figure}
\hbox{\centerline{\includegraphics[width=11cm]{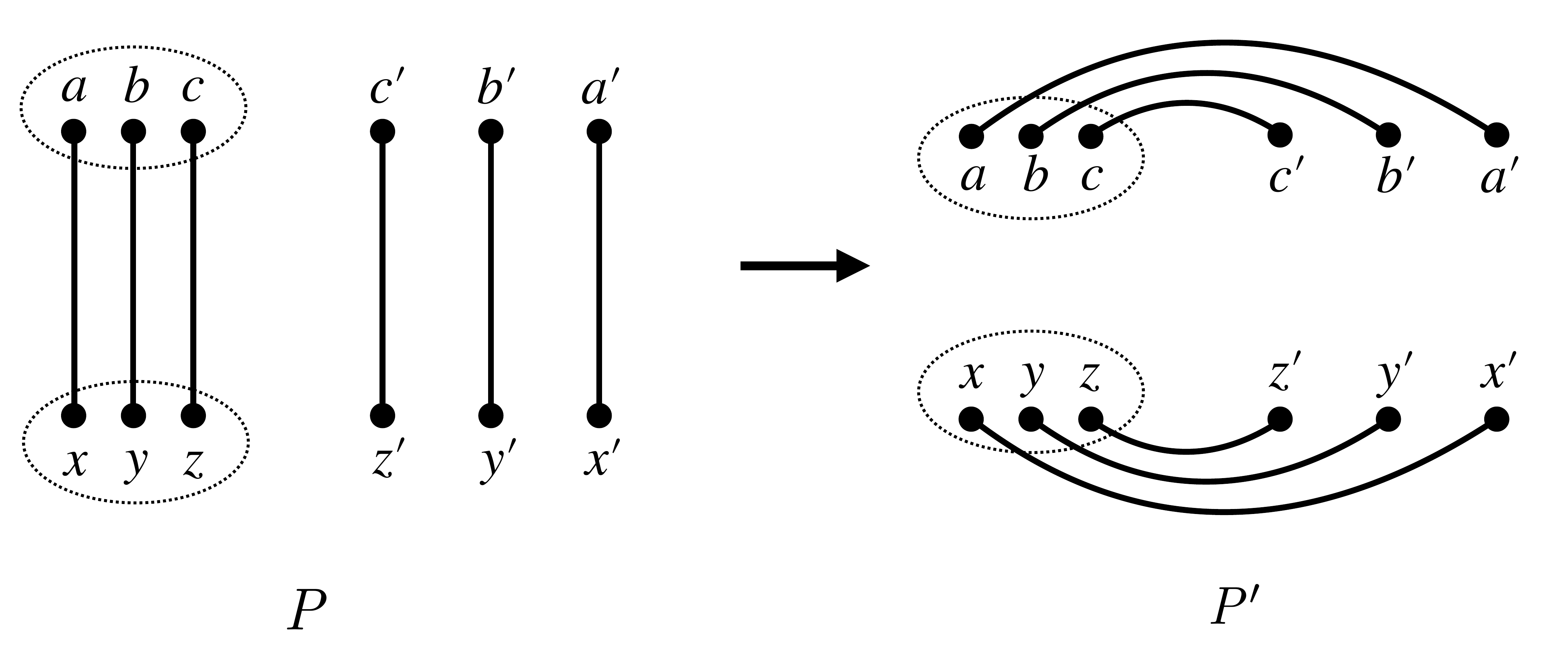}}}
\caption{The switching for triple edges}\label{f:triple}
\end{figure} 

\begin{proof}
The proof is rather similar to that of Lemma~\ref{lem:loop}, so we will go through the details more quickly. The switching is shown in Figure~\ref{f:triple}.
Here we independently pick a triple edge $e$, and three independently chosen simple edges $f_1$, $f_2$, $f_3$. As usual we randomly order the three edges within the triple edge, and then randomly order all six unordered pairs. The switching is valid if the eight vertices involved are distinct, and none of the six edges we would add is already present.

Similarly to before, when choosing each $f_i$ a given vertex is selected with probability $O(1/n)$. It easily follows that the probability of failure due to a vertex collision is $O(1/n)$, and, using maximum degree $d$, that the probability of failure due to an undesired edge being present is $O(d/n)$. So the forward rejection probability is $O(d/n)$.

We turn to backwards rejection, labelling the pairs involved as in Figure~\ref{f:triple}. Formally, given $P'$, the set $S_0$ of potential reverse switchings consists of all $\bs = (a,a',b,b',c,c',x,x',y,y',z,z')$ such that $aa'$ etc are pairs in the pairing, $a$, $b$, $c$ are distinct points within the same vertex, and $x$, $y$, $z$ are distinct points within the same vertex. We often think of $\bs$ as formed from two stars, although the edges of these `stars' are permitted to lie within multiple edges.

Clearly $|S_0|=(nd(d-1)(d-2))^2$, and we may pick a random $\bs\in S_0$ in the obvious way, starting by picking independent random vertices for the centres of the stars. As before, each pair $aa'$ etc.\  is (considered on its own) uniformly random from all $dn$ ordered pairs in $P'$, so each vertex $v(a)$ etc.\ is uniformly random, and the two star components are chosen independently.

We consider six `bad events' $B_{1,j}$ each of the form that some pair such as $aa'$ is part of a multiple edge (there are no loops). By uniformity, we have
\[
 \Pr_\bs(B_{1,j}) = \frac{|B_{1,j}|}{|S_0|} = \frac{4k+6t}{dn} = O(d/n).
\]
In particular, the size of $B_{1,j}$ does not depend on $P'$. Furthermore, $B_{1,j}$ is rapidly sampleable given $P'$ by first picking the relevent pair $aa'$ from all pairs in multiple edges, and working outwards to pick the rest of its star in the obvious way, and then choosing the other star independently. Note that if no $B_{1,j}$ holds then we do indeed have two stars, of simple edges.

We next define events $B_{2,j}$ for all $16$ possible vertex collisions between the two stars. As before, $\Pr_\bs(B_{2,j})=1/n$ for each, and we can easily rapidly sample them.

Finally we define the event $B_{3,1}$ that the vertices selected for $a$ and $x$ are distinct and adjacent in $P'$, and similarly $B_{3,j}$, $j=2,3,4$ for $a'x'$, $b'y'$ and $c'z'$. Again we know the number of pairs of distinct adjacent vertices in $P'$ (it does not depend on $P'$), and this number is $O(dn)$. It follows that each $B_{3,j}$ has the same fixed size and that $\Pr_\bs(B_{3,j})=O(d/n)$. Moreover, $B_{3,j}$ is rapidly sampleable as before.

Since each $B_{i,j}$ has a fixed size, is sampleable, and the sum of the sizes, divided by $s_0$, is $\sum \Pr_\bs(B_{i,j})=O(d/n)$, we can apply Theorem~\ref{th_rrs}. Using the crude bound $\sum \Pr_\bs(B_{i,j})$ on the rejection probability as before completes the proof.
\end{proof}

\section{Bounds on numbers of configurations for a random pairing in $\cG_{k,0,0}$.}\label{sec:bound}

It remains to carry out suitable switchings from $\cG_{k,0,0}$ to $\cG_{k-1,0,0}$ for $k=O(d^2)$. This will be much more complicated than the loop and triple edge cases; so we need some preparation, in particular bounds on the expected numbers of certain configurations in a uniformly random $P\in \cG_{k,0,0}$. For simplicity, we abbreviate $\cG_{k,0,0}$ to $\cSi$.  To bound failure probabilities we essentially want to know the expected number of sub-pairings representing given small multigraphs, such as two paths that intersect in two different places, two double edges incident with the same vertex, a 4-cycle with some edges attached, a triple of stars with two edges between them, etc.  We say that a set $S$ of pairs in a pairing $P$ is a {\em faithful  representation}  of a multigraph $H$ if the pairs correspond to edges of a copy of $H$ in the multigraph corresponding to $P$, and in addition, no   pair in $P$ that is not in $S$ is parallel with any pair in $S$. In particular, the multiplicity of each edge of  $H$ is determined by $S$.

Various  cases of the following result have appeared in papers on enumeration of graphs with given degree sequences, concerning particular multigraphs $H$. We give it for a general $H$ with only single and double edges, but restricted to the current setting of regular pairings.

\begin{lemma}\label{l:doubles}
Assume that $k=o(dn)$ and $ d=o(n)$.   Let $H$ be a fixed multigraph with $v$ vertices, $i$ single edges and  $j$ double edges. The expected number of  faithful  representations of $H$ in  a uniformly random member of $\cSi$ is
$O(k^j n^{v-i-2j}d^{i})$. 
\end{lemma}

\noindent
{\bf Proof.} An {\em $H$-rooted} pairing is one with a faithful representation  of $H$ distinguished.  Let $\cA$  denote the set of $H$-rooted  pairings in $\cSi$. The expectation we are interested in is equal to $|\cA|/|\cSi|$.  We will bound this by considering switchings, here purely as a counting tool, rather than an algorithmic one. 

We consider applying the following switching operation to $P\in \cA$.
\begin{figure}[htb]
\hbox{\centerline{\includegraphics[width=14.5cm]{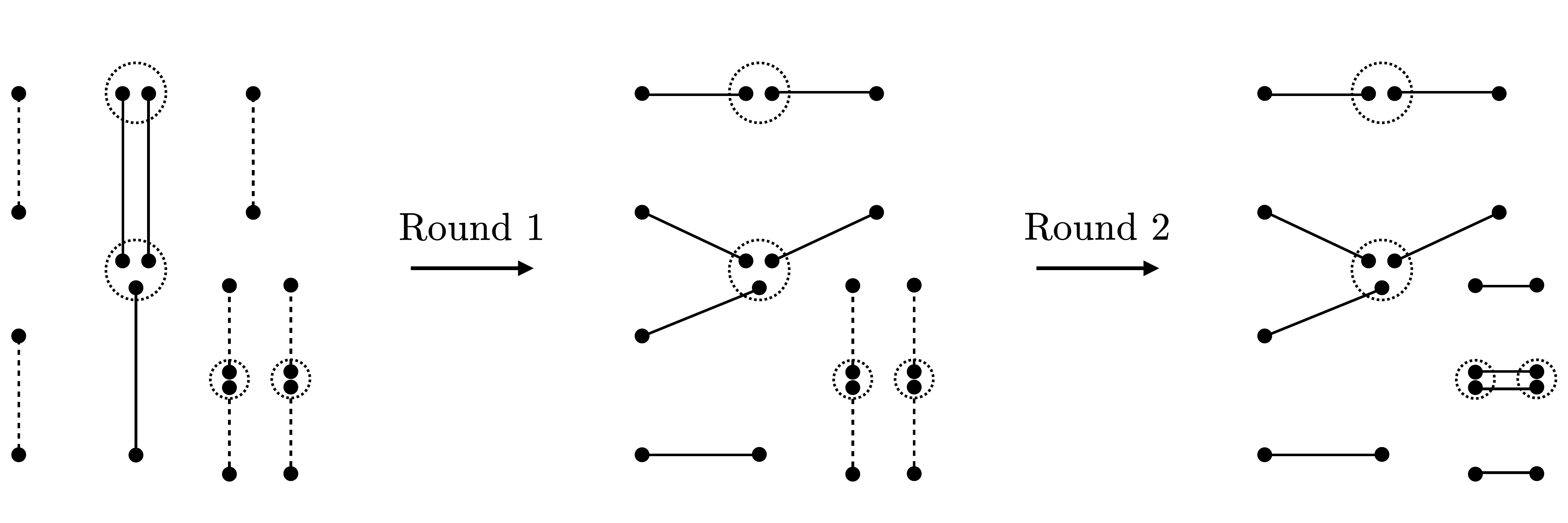}}}
\caption{The switching for a faithful representation $S$ of a graph  $H$ with one double edge and an adjacent single edge. In the leftmost picture, solid lines denote pairs in $S$ and dashed lines pairs in $T$.}\label{f:faithful}
\end{figure}

Let $S$ denote the distinguished faithful representation of $H$ in $P$.  Note that  $S$ has $i$  single pairs  and $j$ double pairs (where by a double pair we mean a set of  two pairs in parallel).  The switching will move the pairs in $S$ to essentially random positions, and then essentially recreate the  double pairs so destroyed,  in new  random positions. First select a set $T$ consisting of $i+4j$ \emph{components} as follows:
\begin{enumerate}[(i)]
\item   $i+2j$ components formed of single pairs in $P$, in 1-1 correspondence with the pairs in $S$, and 
\item  $2j$   components each of which is a 2-path of single pairs,
\end{enumerate}
\noindent such that all $i+4j$ components are vertex disjoint from each other and from $S$, and there are no edges between distinct components of $T$ or between $T$ and $S$.
Next, perform the switching in two rounds of pair-swapping, the first round `swapping out' the pairs in $S$ and the second round `swapping in' $j$ new double pairs, as shown in Figure~\ref{f:faithful}.

  In the first round, for each   pair $ x_1 x_2 \in S$, and its corresponding pair $ x_1' x_2' \in T$,  replace these two pairs by the pairs $ \{x_1,x_1'\}$ and $ \{x_2,x_2'\}$, or the same with $x_1$ and $x_2$ swapped.  In the second round, perform the sub-switching shown on the right in Figure~\ref{f:faithful}  $j$ times, once for each double pair in $S$ (which of course have all been replaced already in the first round).
  Because $S$ faithfully represents $H$, the second round creates exactly the same number of double pairs as were destroyed in the first round, and hence the resulting pairing is a member of $\cSi$.

Now  define a bipartite graph with disjoint vertex sets $U$ and $V$, where $U$ is  a copy of $\cA$ and $V$ is a copy of $\cSi$. 
  A vertex $u\in U$ is adjacent to  $v\in V$ if the  pairing  $P'\in \cSi$ associated with $v$ can be obtained from the pairing $P\in \cA$ associated with $u$ by applying the above switching operation for some choice of the set $T$. We want a lower bound on the degree of the vertices in $U$ and an upper bound on the degree of vertices in $V$. 
  
We first observe a simple {\em upper} bound on the degree of vertices in $U$.  The number of ways of choosing the components of $T$, ignoring the restriction that each pair must be single, and choosing which way to insert the new edges, is at most $b_1:=(dn)^{i+2j}\big(nd(d-1)\big)^{2j}$, since each vertex has degree $d$. If all these choices were made at random, easy counting shows that the probability of a  vertex being wrongly in common between two pairs is $O(1/n)$, the probability of  two given chosen pairs being accidentally adjacent is $O(d/n)$, and the probability that  any chosen pair is in a multiple edge is $O(k/dn)$. Thus the number of valid choices of $T$ is asymptotic to the upper bound $b_1$ stated above, which we may use as an asymptotic lower bound. The required {\em lower} bound on the degree of $u\in U$ is then  $\Omega(b_1)$.  
  
For an upper bound on the degree of a vertex (pairing)  $P\in V$, note that there are $O(k^j)$ ways to choose the double pairs in $P$ that were created in the switching in round 2, and $O\big((dn)^{2j}\big)$ ways to choose the other pairs created in the second round. In the first round, exactly $2i+4j$ pairs were created, and these are all incident with the $v$ vertices involved in the pairs in $S$.  
 The number of choices of these vertices and pairs is thus $O(n^vd^{2i+4j})$. Given all this information, the number of choices of the replacements made in the switching is $O(1)$, and hence the degree of  $P$ is $O(b_2)$ where $b_2=k^j(dn)^{2j}n^vd^{2i+4j}$. 

The ratio $|U|/|V|=|\cA|/|\cSi|$ is bounded above by the maximum degree of vertices in $V$ divided by the minimum degree of vertices in $U$, which is   
$$
O(b_2/b_1)=O\left(\frac{k^j(dn)^{ 2j}n^vd^{2i+4j}}{(dn)^{i+2j}\big(nd(d-1)\big)^{2j}}\right)
= O(k^j n^{v-i-2j}d^{i})
$$
as required. (Note that the  final bound is   valid even if $d=1$  since then $j=0$.)\qed

\begin{corollary}\label{c:doubles}
Assume that $d=o(n)$ and $k=O(d^2)$. Let $H$ be a multigraph with $v$ vertices and $e$ edges in total (counted with multiplicity). The expected number of copies of $H$ in  the multigraph corresponding to  a uniformly random member of $\cSi$ is $O(n^v(d/n)^e)$.
\end{corollary}
\begin{proof}
  Firstly, pairings in $\cSi$ have no loops or triple or higher multiplicity edges, so we may assume $H$ has $i$ single and $j$ double edges with $i+2j=e$; otherwise the required expectation is zero.

Next, for faithful copies Lemma~\ref{l:doubles} and the assumption $k=O(d^2)$ gives us a bound of $O(d^{2j}n^{v-i-2j}d^i) = O(d^e n^{v-e})$, as required. Finally, any possible non-faithful copy (obtained by doubling one or more single edges) has more edges, so Lemma~\ref{l:doubles} gives a smaller expectation for those.
\end{proof}

\section{Main switching}\label{sec:switching}

In this section we describe our main switching, used for reducing the number of double edges in a random $P\in\cSi$. A new feature of this is that if `one thing goes wrong' (in certain ways) in attempting the switching, we do not give up, but rather attempt to fix that immediately. More specifically, the switching consists of either one or two stages. In all cases,   the same first stage is attempted. If it produces a pairing in $\cG_{k-1}$, the second stage is not used. If the only problem is just one new double edge being created (after deleting an old one),  we immediately apply the second stage of the switching to attempt to remove that double edge, which gives the two-stage switching overall. Rejection occurs if the first stage encounters any other type of problem, or if the second stage is called for but does not produce a pairing in $\cG_{k-1}$.  We shall see that  the probability that the second stage is entered is  $O(d/n)$, and that the overall probability that   rejection occurs is $O(1/n)$.  This refers to `forwards' rejection. Backwards rejection will occur later when we use reciprocal rejection sampling. 

\begin{figure}
 \hbox{\centerline{\includegraphics[width=10cm]{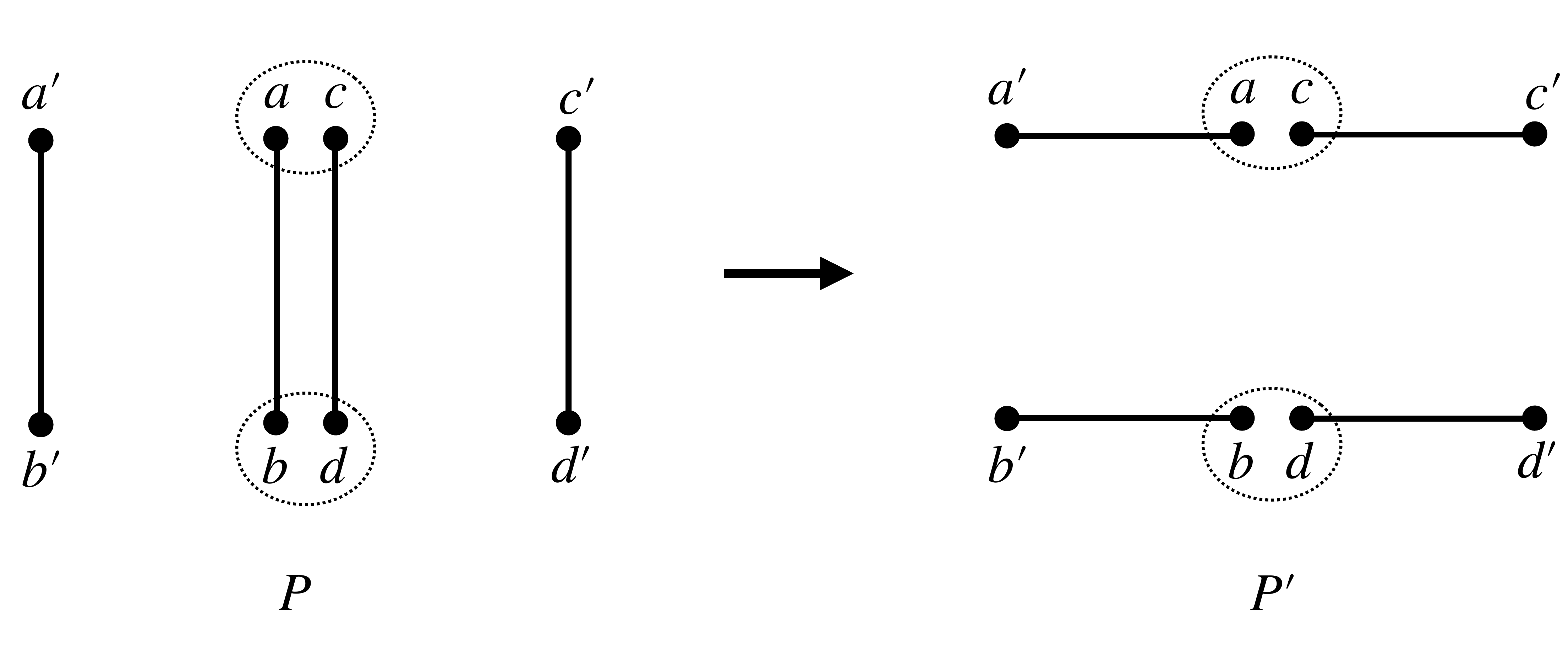}}}
\caption{The one-stage version of the main switching}\label{f:mains1}
\end{figure}

Let $P\in \cSi$. For the first stage we proceed as follows, which is the main switching in~\cite{MWgen} and~\cite{AGW}.  Choose  a double pair in $P$  at random and label the points randomly subject to one pair being $ab$  the other $cd$, and with   $a$ and $c$ in the  same vertex. Also  independently  choose two  {\em single} pairs  uniformly at random (here single means not parallel to another pair, and we really do permit them to be identical), labelled randomly as $a'b'$ and $c'd'$. The layout of these four pairs is as shown in  Figure~\ref{f:mains1}.  If the  four pairs do not determine six distinct vertices, the switching is rejected. Otherwise, if none of the four possible edges $v(a)v(a')$, $v(b)v(b')$ etc.\ is present (as a single or double edge) in the multigraph of $P$, the first stage succeeds, and the switching consists of deleting all four pairs $ab$ etc and inserting the pairs $aa'$, $bb'$, $cc'$ and $dd'$. This produces a pairing $P'\in \cG_{k-1}$. In all other cases, rejection occurs after the first stage, unless exactly one of those four edges is present and is a single edge. In that case, as mentioned above the switching proceeds to a second stage.

\begin{figure}
\hbox{\centerline{\includegraphics[width=12cm]{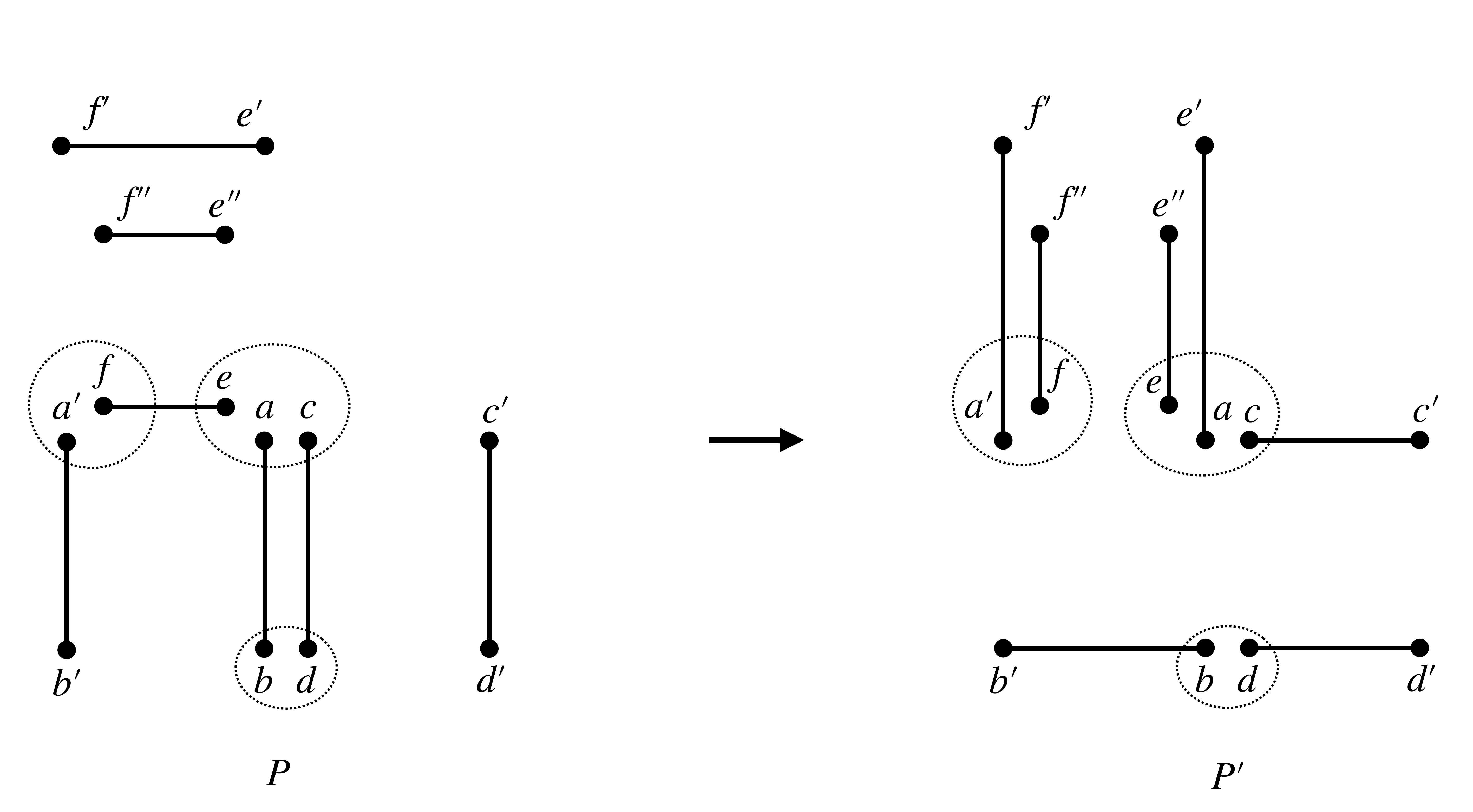}}}
\caption{The two-stage version of the main switching}\label{f:main}
\end{figure}

By symmetry we may now assume there a single pair $ef$ in $P$ with $v(e)= v(a)$ and $v(f)=v(a')$. In the second stage, a further selection is made of two single pairs $e'f'$ and $e''f''$. If these pairs involve a vertex already seen, or if any of the edges $v(a)v(e')$, $v(a)v(e'')$, $v(a')v(f')$, of $v(a')v(f'')$ is present (either as single or double), the switching is rejected. Otherwise, the pairs $ab$, $cd$, $a'b'$, $c'd'$, $e'f'$ and $e''f''$ are deleted from $P$ and replaced with $ae'$, $ee''$, $a'f'$, $ff''$, $cc'$, $bb'$ and $dd'$. This also produces a pairing $P'\in \cG_{k-1}$;
see Figure~\ref{f:main}. 
 
Unlike in the above cases of loops and triple edges, the next lemma argues about the rejection probability for a {\em random} pairing in $\cSi$. We explain further in a remark after proving the lemma. 
  
\begin{lemma}\label{l:f-rejection}
Suppose that $d=o(n)$ and $k=O(d^2)$. When the main switching (including the second stage when called for) is applied to an element of $\cSi$ chosen uniformly at random, the probability of  forward  rejection occurring is $O(1/n+d^2/n^2)$.
\end{lemma}  

\begin{proof}
We begin with the first stage. Arguing as for the loop and triple edge phases, the probability that an unwanted vertex coincidence occurs is $O(1/n)$. This leaves us with edge conflicts.
 The number of ways of choosing and labelling the pairs in the first stage, given a pairing $P$ (before considering possible rejections), is exactly $ f_1:=4k(dn-4k)^2$, since the double pair is chosen and labelled in $4k$   ways. Since $k=o(dn)$, $f_1\sim 4kd^2n^2$.  Each  situation in the first stage that involves at least  two edge conflicts  but no vertex conflict 
 requires $s$ forbidden single edges and $t$ cases of forbidden double edges, with $s+2t\ge 2$.  Let $H$ be the multigraph represented by the chosen pairs (viewed as edges) and conflicting edges. Then $H$ has $j=1+t$ double edge(s), $i=2+s$ single edges and   $v = 6$ vertices.
By Lemma~\ref{l:doubles}, the expected number of such faithful representations is  $O(k^{1+t}n^{2-s-2t}d^{2+s})=O(f_1(k/n^2)^t(d/n)^s)=O(f_1(k/d^2)^t(d/n)^{s+2t})$. We know $s+2t\ge 2$, and $k=O(d^2)$ by assumption. Hence the probability of rejection in the first stage of the switching is $O(1/n+d^2/n^2)$.  A similar  argument shows that the probability that there is just one edge conflict, and the switching procedure  enters the second stage, is $O(d/n)$.

If the second stage is actioned, rejection can only happen if there is a coincidence or adjacency of the vertices containing $e'$, $f'$, $e''$ and $f''$ with each other or with a vertex involved in the first stage (apart from the adjacencies $e'f'$ and $e''f''$).
 Using only the uniform random choice of $e'f'$ and $e''f''$ from pairs forming single edges, arguing as in Section~\ref{sec:loop}, the probability of such a collision is $O(d/n)$. Hence, recalling that the second stage is entered with probability $O(d/n)$,  the overall (unconditional) probability of rejection in the second stage is $O(d^2/n^2)$, as required.
\end{proof}

\noindent Remark: when dealing with loops and triple edges, all our bounds on rejection probabilities were uniform over the input. In the double-edge case above, this is not the case. There are two obstructions, arising from adjacent double edges, or a 4-cycle in which one edge is double; in cases where there are many of these configurations, the rejection probability may be significantly larger. Fortunately this does not matter, since we only need to bound the probability of rejection starting from a uniformly random input pairing. This is why expectation bounds over random pairings in $\cSi$ are needed. A similar issue arises with the reciprocal rejection below.

\subsection{Reciprocal rejection sampling for the main switching}

Suppose now that $d=O(\sqrt n)$ and $k=O(d^2)$.

Note that the way we chose the edges in the switching ensures that, no matter how many valid switchings there are and of which type, the conditional probability (given the starting  pairing  $P$) that a given $i$-stage switching ($i=1$ or 2) is performed is $1/f_i$, where $f_1$ is as in the proof of Lemma~\ref{l:f-rejection} and $f_2=f_1 (dn-4k)^2$. 
To complete the proof of part (iii) of Lemma~\ref{l:transformers}  it remains to carry out reciprocal rejection: whenever we have carried out an $i$-stage switching to arrive at $P'\in\cG_{k-1}$, we accept with probability  $\delta_i/d_i(P')$, where  $d_i(P')$ is the number of (valid) $i$-stage switchings that can produce $P'$ and $\delta_i$ is a suitable constant. In this way, with $P$ uniform, the total probability of arriving at each $P'\in \cG'$ is the same, as required. For $\delta_i$ suitably large, the desired overall acceptance probability will be achieved.

\begin{lemma}\label{l:mainr1}
 Suppose $d=O(\sqrt{n})$ and $k=O(d^2)$. 
We may carry out reciprocal rejection sampling for one-stage switchings  rapidly, such that each switching creating a pairing $P'\in\cG_{k-1}$ is accepted with probability $\delta_1/d_1(P')$, where $\delta_1$ is a fixed constant. Moreover, $\delta_1$ can be chosen such that the    overall  backward  rejection probability is $O(1/n)$, averaged over the uniformly random input $P\in \cSi$ and the random choice of the switching (before considering forward rejection).
\end{lemma}

\begin{proof}
Given $P'\in \cG_{k-1}$, let $S_0$ (signifying the set of potential switchings that can create $P'$) consist of all tuples $\bs=\{(a',a,b,b',c',c,d,d')\}$ of points where $aa'$, $bb'$ etc.\ are paired, and such that $a$ and $c$ are distinct points in the same vertex, and similarly $b$ and $d$, as shown in the diagram in the right hand side of Figure~\ref{f:mains1}.
So $s_0=|S_0|=(nd(d-1))^2$ for all $P'\in \cG'$.  
Thus, each element of $S_0$ is essentially a pair of walks of length 2 in the corresponding multigraph. (These are walks rather than paths since for simplicity we permit traversing both pairs in a double edge.)  Although in general the relevant vertices are not distinct, we will  refer to   $\bs$ as formed from two {\em walk components}, corresponding to $a'a,bb'$ and $c'c,dd'$.

The elements of $S_0$ that denote valid switchings creating $P'$ from elements   $P\in \cSi$ are those not falling into any of the following `bad' events,  where as before we turn $S_0$ into a probability space with the uniform measure $\Pr_\bs$:

(1) Let $B_{1,1}$ consist of all $\bs \in S_0$ such that $aa'$ is one of the pairs in a double edge, and similarly $B_{1,j}$, $j=2,3,4$ for $bb'$, $cc'$ and $dd'$. Then $|B_{1,j}|= 4(k-1)(d-1)nd(d-1)$,   and $B_{1,j}$ is rapidly sampleable. To see this, note that there are $k-1$ double edges in $P'$,   so there are $4(k-1)$ ways to chose $(a,a')$. After this, there are $d-1$ choices for $c$, and $nd(d-1)$ choices for the other  walk  component. Note that $\Pr_\bs(B_{1,j})=O(k/(dn))=O(d/n)$.

If no $B_{1,j}$ holds, then the two walk components of $\bs$ are paths of single edges, though each still might intersect the other at vertices or edges.

(2) Define nine events $B_{2,j}$ corresponding to vertex collisions between the first and second  walks. 
As in previous sections, we have $\Pr_\bs(B_{2,j})= 1/n$, and we can rapidly sample from each $B_{2,j}$. The key to seeing this is that picking randomly from $S_0$, each of the six vertices involved is uniform (since the four pairs are), and we have independence between the two components. For sampling, we can  explore each component working out randomly from any randomly generated starting vertex.

If no $B_{1,j}$ or $B_{2,j}$ holds then $\bs$ has two vertex-disjoint path components, and represents a valid switching from some $P\in\cSi$ to $P'$ unless there are existing edges joining `corresponding' vertices.

(3) Let $B_{3,1}$ be the event that $v(a)$ and $v(b)$ are adjacent in $P'$, and similarly $B_{3,2}$ and $B_{3,3}$ for $v(a')v(b')$ and $v(c')v(d')$. As in previous cases, $v(a)$ and $v(b)$ are independent and uniformly random, and there are exactly $dn-2(k-1)=O(dn)$ ordered pairs of distinct adjacent vertices, so $\Pr_\bs(B_{3,i})=(dn-2(k-1))/n^2=O(d/n)$. As before, these events are rapidly sampleable.

The only  conditions  of Theorem~\ref{th_rrs} remaining to check are (iv)  and (v). As before, it is trivial to rapidly check which of the other bad conditions are satisfied, given an $\bs$ that satisfies one of them, since it only requires checking the adjacencies or equalities of vertices in $\bs$,  and (v) holds for $n$ large by our upper bounds on the $\Pr_s(B_{i,j})$.

We now turn to the (backward) rejection probability.
We start by considering a fixed $P'$, and let $\eta(P')$ be the probability that we reject given that we arrive at $P'$.
From Theorem~\ref{th_rrs}, $\eta(P')$ is at most twice the probability  in the space $\Pr_\bs$ that two or more $B_{i,j}$ hold. Note that vertex collisions of the form $v(a')=v(c')$ or $v(b')=v(d')$ have probability $O(k/(d(d-1)n))=O(1/n)$, which is negligible for us. So it suffices to bound the probability of the event $E$ that we have six distinct vertices, but two distinct $B_{i,j}$ hold. In this case our $\bs$ is chosen from some subset of the pairs of $P'$ with six vertices and six edges, counted with multiplicity. 
Call such a subset a `bad subset'. In summary,
\[
 \eta(P') = O\left( \frac{bs(P')}{n^2d^4} \right) + O(1/n),
\]
where $bs(P')$ is the number of bad subsets of $P'$.

Considering just one of the two forbidden edges present,  we easily obtain the bound $bs(P')=O(nd^5)$ and hence $\eta(P')=O(d/n)$. Unfortunately this bound is not as small as we would like, and for some $P'$ (for instance one whose graph consists entirely of disjoint complete $d$-regular  components) the bound cannot be improved.
  However, we can still  bound the \emph{expected} backward rejection probability $\eta$, which is
\[
 \eta= \E_{P,\bs^+} [ \eta(P') ],
\]
where $\E_{P,\bs^+}$ denotes expectation over the uniform choice of $P\in  \cSi$  and the choice of the (forward) switching $\bs^+$, $P'$ is the pairing resulting after $\bs^+$ if forward rejection does not occur (i.e.\ $\bs^+$ is accepted), and  we interpret $\eta(P')$ as 0 if forward rejection occurs  (and so backward rejection does not).

Clearly,
\[
 \eta = O\left(\frac{ \E_{P,\bs^+} [ bs(P') ] }{n^2d^4} \right) + O(1/n).
\]
At this point there is a subtlety: defining $P'$ from $P$, $\bs^+$, the distribution of $P'$ (conditioned on forward rejection not happening) is \emph{not} uniform; this is the whole point of the backward rejection phase. However, it is \emph{almost} uniform since the  backward  rejection probability $\eta(P')$ is always  $O(d/n)=o(1)$, as shown above, and after rejection $P'$ is uniformly distributed.
 Hence
\[
 \eta = O\left(\frac{ \E_{P'} [ bs(P')] }{n^2d^4} \right) + O(1/n),
\]
where now we are averaging over a uniform element of $\cG_{k-1}$.

At this point we can now apply Corollary~\ref{c:doubles} to conclude that $\E_{P'} [ bs(P') ] = O(n^6 (d/n)^6 ) = O(d^6)$, so we see that  the backward rejection probability for one-stage switchings is 
\[
 \eta = O(d^2/n^2)+O(1/n) = O(1/n),
\]
as required.
\end{proof}

We next consider reciprocal rejection sampling for the two-stage switchings. Note that there are four variants of these, depending on which of the four forbidden edges was present. We assume in the following that one variant is specified.

\begin{lemma}\label{l:mainr2}
 Suppose that $d=O(\sqrt{n})$ and $k=O(d^2)$. 
We may carry out reciprocal rejection sampling for two-stage  switchings rapidly,  such that each switching creating a pairing $P'\in\cG_{k-1}$ is accepted with probability $\delta_2/d_2(P')$, where $\delta_2$ is a fixed constant. Moreover, $\delta_2$ can be chosen such that the  (backward)  rejection probability for the reciprocal sampling is   $O(d/n)$ for each $P'\in \cG_{k-1}$.
\end{lemma}

\begin{proof}
The argument is very similar to the one for Lemma~\ref{l:mainr1}, so we only give an outline. The only major difference is that we only need the weaker bound on rejection probability. Firstly, our $S_0$ consists of all 14-tuples of points forming two paths of length two and a star with three edges, as in the right hand side of Figure~\ref{f:main}, where we do not yet insist that the endvertices of the paths or leaves of the star are distinct from each other. Thus $|S_0|= (nd(d-1))^2 nd(d-1)(d-2)$.

As usual we have some bad events. There are seven of the form `a particular pair is one of the edges in a double edge'. As before, when choosing $\bs$ uniformly from $S_0$, by uniformity of the pairs each has probability exactly $4(k-1)/(dn)=O(d/n)$, and each is rapidly sampleable. If none hold, the vertices within each path/star component are distinct.

We now have $3\times3 + 3\times 4+ 3\times 4$ events corresponding to vertex collisions between components, each with probability exactly $1/n$, and all rapidly sampleable.

Finally, we have six events that some pair of vertices we wish to be non-adjacent is adjacent. Each of these has the same probability for each $P'$, and in each case it is $O(d/n)$.

We see that $\bs$ corresponds to a valid reverse switching if and only if none of these bad events hold. Now we simply apply Theorem~\ref{th_rrs}. The weaker bound \eqref{rrprob0} on the rejection probability shows that it is $O(d/n)$.
\end{proof}

We are now ready to complete the proof of Lemma~\ref{l:transformers}, and thus Theorem~\ref{th1}, by the argument we described after the statement of Lemma~\ref{l:transformers}.

\begin{proof}[Proof of Lemma~\ref{l:transformers}]
We have established (i) and (ii) already in   Lemmas~\ref{lem:loop} and~\ref{lem:triple}.

For (iii),  we may assume $d=O(\sqrt{n})$. Putting the above pieces together, starting at a uniform $P\in \cG_{k,0,0}$ we carry out our described forward switching (or reject). If the one-stage switching is successful then  we then carry out the rejection sampling as in Lemma~\ref{l:mainr1}, and if the two-stage switching is called for, rejection sampling as in Lemma~\ref{l:mainr2}.  By Lemma~\ref{l:f-rejection} the overall forward rejection probability is $ O(1/n+d^2/n^2)=O(1/n)$. By Lemma~\ref{l:mainr1} the backward rejection probability in the one-stage switching is $O(1/n)$ (averaged over the input $P$). Also, as noted in the proof of that lemma,   the probability of doing a two-stage switching is $O(d/n)$, and  the subsequent backward rejection probability is $O(d/n)$ by Lemma~\ref{l:mainr2}, giving overall probability $O(d^2/n^2)$ of backward rejection due to stage 2. Since $d=O(\sqrt n)$, the overall rejection probability is  $O(1/n)$ and hence  $O(1/d^2)$ as required.
\end{proof}

\bigskip\noindent
 {\bf AI declaration:} The results in this paper were proved, and the paper was written, without the use of AI.

\end{document}